\documentclass[a4paper,11pt]{article}
\usepackage{amsmath,amsfonts,mathrsfs,amssymb,amsthm,color}
\usepackage{indentfirst,microtype,needspace}
\usepackage[hidelinks]{hyperref}
\numberwithin{equation}{section}

\newtheorem{theorem}{Theorem}[section]
\newtheorem{lemma}{Lemma}[section]
\theoremstyle{definition}
\newtheorem{example}{Example}[section]
\newcommand{\R}{\mathbb R}
\newcommand{\dd}{\,\mathrm{d}}
\newcommand{\degLS}{\deg_{\mathrm{LS}}}
\DeclareMathOperator{\osc}{osc}
\hypersetup{
  pdfauthor={Ao Xiao and Fangfang Zhou},
  pdftitle={Existence and sharp asymptotics of positive radial solutions to an indefinite Minkowski-curvature Neumann problem},
  pdfsubject={Nonlinear elliptic equations and Neumann boundary conditions},
  pdfkeywords={Minkowski curvature, indefinite weight, radial solution, Neumann problem}
}

\begin{document}

\title{Existence and sharp asymptotics of positive radial solutions\\
to an indefinite Minkowski-curvature Neumann problem}
\author{Ao Xiao$^{\ast}$ \quad Fangfang Zhou\\
{\small College of Mathematics and Statistics, Northwest Normal University,}\\
{\small Lanzhou 730070, Gansu, P.~R.~China}}
\date{}
\maketitle
\footnotetext[0]{\hspace*{-1.8em}E-mail addresses:
\href{mailto:xiaoao2math@163.com}{xiaoao2math@163.com} (A.~Xiao),
\href{mailto:xcwdcsy111@163.com}{xcwdcsy111@163.com} (F.~Zhou).\\
$^{\ast}$Corresponding author: Ao Xiao.}

\begin{abstract}
For an indefinite weight \(a\), we study positive radial solutions of
\[
 -\operatorname{div}\!\left(\frac{\nabla U}{\sqrt{1-|\nabla U|^2}}\right)
 =\lambda a(|x|)g(U)\ \text{in }B_R,\qquad
 \partial_\nu U=0\ \text{on }\partial B_R.
\]
We give an existence criterion for all \(\lambda>0\), uniform
small-\(\lambda\) asymptotics for \(g(s)=e^{s^p}-1\), and an exact
growth threshold for a class of weights with one sign change.
\end{abstract}

{\small\noindent\textbf{Keywords:} Minkowski-curvature operator, Neumann problem,
indefinite weight, positive radial solution, small-parameter asymptotics.\par}
{\small\noindent\textbf{2020 Mathematics Subject Classification:}
Primary 35J93. Secondary 35B09, 35B40, 34B18.\par}

\baselineskip 20pt

\section{Introduction}

Let \(B_R=\{x\in\R^n:|x|<R\}\), where \(R>0\) and \(n\geq2\).
We consider the problem
\begin{equation}\label{eq:neumann}
\begin{cases}
-\operatorname{div}\!\left(\dfrac{\nabla U}{\sqrt{1-|\nabla U|^2}}\right)
   =\lambda a(|x|)g(U) & \text{in }B_R,\\[5pt]
\partial_\nu U=0 & \text{on }\partial B_R,
\end{cases}
\end{equation}
where \(\nu\) is the outward unit normal and \(\lambda>0\).
A positive radial solution is a function \(U(x)=v(|x|)\) in
\(C^1(\overline{B_R})\) with \(U>0\) on \(\overline{B_R}\) and
\(\|\nabla U\|_\infty<1\) that satisfies the equation weakly and the
boundary condition pointwise.

The operator in \eqref{eq:neumann} arises in the prescribed mean curvature
equation for spacelike graphs \cite{BS}. For this operator with
Dirichlet data, Ma and Chen \cite{MC} obtained multiple positive
radial solutions in a ball,
and Ma, Chen and Gao \cite{MCG} established a necessary integral
condition and a lower bound on the maximum of positive solutions in
a prescribed range. Chen and Goodrich \cite{CG} studied the global
solution structure and asymptotic behavior for a \(k\)th mean
curvature problem in Minkowski space.

Bereanu, Jebelean and Mawhin \cite{BJM} studied radial Neumann
problems for the Euclidean and Minkowski mean curvature operators.
For the Minkowski operator, Chen and Duan \cite{CD} obtained an
Ambrosetti--Prodi solvability threshold for a one-dimensional Neumann
problem with a nonnegative weight. In the semilinear Neumann problem
with an indefinite weight, Chen and Ma \cite{CM} used bifurcation to
determine parameter intervals with different numbers of positive
nonconstant radial solutions.

For indefinite Minkowski-curvature equations, Boscaggin, Feltrin
and Zanolin \cite{BFZ} proved existence for every positive parameter
in the one-dimensional Neumann and periodic problems under a growth
condition at infinity. They also proved that the maximum diverges as
\(\lambda\to0^+\). Global branches of one-dimensional Neumann
solutions were studied in \cite{MSZ,SMY}. On a ball, Boscaggin and
Feltrin \cite{BF} obtained two positive radial solutions for large
\(\lambda\) under hypotheses that include power nonlinearities. Ma,
Xu and He \cite{MXH} studied nonconstant positive radial solutions
for a related curvature Neumann problem. On bounded convex domains,
Ziegele \cite{Z} studied multiplicity and the large-parameter limit
for power nonlinearities.

Put \(b(r)=r^{n-1}a(r)\), \(b^-=\max\{-b,0\}\) and
\(G(s)=\int_0^s g(t)\dd t\). The Neumann condition forces the balance
\(\int_0^R b(r)g(v(r))\dd r=0\), as shown in Section~\ref{sec:prelim}.
This balance excludes positive constants when \(b\) has negative mean
and \(g>0\) on \((0,\infty)\). The slope bound gives
\(\max v-\min v\leq R\). We ask how the growth of \(g\) controls
existence for all \(\lambda>0\) and the height of positive radial
solutions as \(\lambda\to0^+\).

The following assumptions describe the sign of the weight and the
behavior of the nonlinearity near zero.

\smallskip
\noindent\textbf{(A)}
The weight \(a\in L^\infty(0,R)\) satisfies
\(\int_0^R b(r)\dd r<0\). There are finitely many pairwise disjoint
closed intervals \(I_i=[\sigma_i,\tau_i]\subset[0,R]\),
\(1\leq i\leq m\), \(m\geq1\), such that \(a\geq0\) a.e.\ on
\(I=\bigcup_{i=1}^m I_i\) and \(a\leq0\) a.e.\ elsewhere. We require
\[
 A_i=\int_{I_i} b(r)\dd r>0\quad (1\leq i\leq m),
 \qquad A_*=\min_{1\leq i\leq m}A_i.
\]

\noindent\textbf{(G\(_0\))}
The function \(g\colon[0,\infty)\to[0,\infty)\) is continuous,
\(g(0)=0\), \(g(s)>0\) for \(s>0\), and
\[
 \lim_{s\to0^+}\frac{g(s)}s=0,\qquad
 \lim_{(s,\omega)\to(0^+,1)}\frac{g(\omega s)}{g(s)}=1.
\]

\Needspace{5\baselineskip}
\begin{theorem}\label{thm:existence}
Assume \textup{(A)} and \textup{(G\(_0\))}. If
\begin{equation}\label{eq:growth}
 \liminf_{s\to\infty}\frac{g(s)}{G(s)}
 > K,\qquad K=\frac{2\|b^-\|_{L^\infty(0,R)}}{A_*},
\end{equation}
then \eqref{eq:neumann} has a positive radial solution for every
\(\lambda>0\).
\end{theorem}

In \cite[Theorem~2.1]{BFZ} the mass entering the one-dimensional
criterion is the minimum over subintervals of length one quarter of
each positive interval. Our estimate uses the mass on one side of a
maximum point. One side carries at least half the total mass, regardless
of its length. This accounts for the factor \(2\) in \eqref{eq:growth}.
The estimate uses monotonicity of the primitive \(G\) alone, so \(g\)
need not be eventually monotone.

\Needspace{7\baselineskip}
\begin{theorem}\label{thm:asymptotics}
Assume \textup{(A)} and let \(g(s)=e^{s^p}-1\), \(p>1\).
There is a positive radial solution of \eqref{eq:neumann} for every
\(\lambda>0\). Write \(L_\lambda=(\log(1/\lambda))^{1/p}\) for
\(0<\lambda<1\). As \(\lambda\to0^+\),
\begin{equation}\label{eq:profile}
 \|U-L_\lambda\|_{L^\infty(B_R)}=o(1)
\end{equation}
uniformly over all positive radial solutions \(U\).
If, in addition, \(a\geq a_0>0\) a.e.\ on \(I\), then
\begin{equation}\label{eq:rate}
 \|U-L_\lambda\|_{L^\infty(B_R)}
 =O\!\left(\frac{\log L_\lambda}{L_\lambda^{p-1}}\right)
\end{equation}
with the same uniformity.
\end{theorem}

Theorem~\ref{thm:asymptotics} shows that the solutions flatten and
determines their height even when the weight vanishes on subintervals.
For the exponential family
\(g(s)=s^q e^{\mu s}\), the sufficient condition \eqref{eq:growth}
reduces to \(\mu>K\). When the weight is positive in a central ball
and negative in the surrounding annulus, the exact growth threshold
is given by a single integral.

\begin{theorem}\label{thm:threshold}
Assume \textup{(A)} with \(I=[0,\rho]\), \(0<\rho<R\), and suppose
that for some \(a_0>0\),
\[
 a\geq a_0\ \text{a.e. on }(0,\rho),\qquad
 a\leq-a_0\ \text{a.e. on }(\rho,R).
\]
Let \(g(s)=s^q e^{\mu s}\), \(q>1\), \(\mu\geq0\), and denote by
\(\mu_*\) the unique positive zero of
\[
 \Phi(t)=\int_0^R b(r)e^{-tr}\dd r.
\]
If \(\mu\geq\mu_*\), problem \eqref{eq:neumann} has a positive radial
solution for every \(\lambda>0\). If \(0\leq\mu<\mu_*\), it has no
positive radial solution for all sufficiently small \(\lambda>0\).
\end{theorem}

In contrast with the one-dimensional setting of \cite{BFZ}, we study
radial solutions on a ball and estimate the flux using the mass of the
weight on one side of a maximum point. For \(g(s)=e^{s^p}-1\) with \(p>1\), we determine the
height up to \(o(1)\), uniformly over all positive radial solutions,
and give a convergence rate under the additional positivity
condition of Theorem~\ref{thm:asymptotics}. The bound involving \(K\)
in Theorem~\ref{thm:existence} is sufficient for existence at every
\(\lambda>0\). For the one-sign-change weights and exponential family
in Theorem~\ref{thm:threshold}, existence at every \(\lambda>0\) is
equivalent to the integral condition \(\Phi(\mu)\geq0\), including
the critical case \(\Phi(\mu)=0\).

\begin{example}\label{ex:step}
Take \(R=2\), \(a=1\) on \((0,1)\) and \(a=-1\) on \((1,2)\).
Although the unweighted integral of \(a\) vanishes,
\(\int_0^2 b=(2-2^n)/n<0\). Here \(A_*=1/n\) and \(K=n2^n\).
Thus Theorem~\ref{thm:existence} applies to \(g(s)=s^q e^{\mu s}\)
for \(q>1\) and \(\mu>n2^n\), since \(g(s)/G(s)\to\mu\).
Subsection~\ref{sec:threshold} computes the threshold from
Theorem~\ref{thm:threshold} for \(n=2\).
Theorem~\ref{thm:existence} also applies to
\[
 g(s)=s^q e^{\mu s}(2+\sin s^2),\qquad q>1,\quad \mu>3n2^n.
\]
Indeed, comparison with \(s^q e^{\mu s}\) gives
\(\liminf g/G\geq\mu/3\), while \(g'\) changes sign infinitely often.
For \(g(s)=e^{s^p}-1\), the estimate \eqref{eq:rate} holds.
\end{example}

Section~\ref{sec:prelim} gives the radial estimates and reduces
existence to an a priori bound for a family of perturbed problems.
Section~\ref{sec:proof} proves the three theorems in order. The flux
estimate gives the bound for general weights and controls the maximum
in the small-parameter limit. At the exact threshold, the single sign
change gives a more precise profile for the perturbed problem.

\section{Preliminaries}\label{sec:prelim}

\subsection{Radial formulation}

Write \(\phi(s)=s/\sqrt{1-s^2}\) for \(|s|<1\) and
\(\psi(y)=\phi^{-1}(y)=y/\sqrt{1+y^2}\). For a radial right-hand side
\(F\in L^\infty(0,R)\), the Neumann equation in \eqref{eq:neumann}
reduces to
\begin{equation}\label{eq:radial}
 P(r)=r^{n-1}\phi(v'(r)),\qquad
 P'(r)=-r^{n-1}F(r),\qquad P(0)=P(R)=0,
\end{equation}
where \(v\in C^1([0,R])\), \(\|v'\|_\infty<1\) and \(P\) is absolutely
continuous. Indeed, radial test functions supported away from zero give
the equation for \(P\) in distributions. It extends to the closed
interval in integral form since \(P\) is continuous and \(r^{n-1}F\)
is integrable. Conversely, \eqref{eq:radial} gives
\begin{equation}\label{eq:slope}
 |v'(r)|=\left|\psi\!\left(\frac{P(r)}{r^{n-1}}\right)\right|
 \leq \frac{1}{r^{n-1}}\int_0^r t^{n-1}|F(t)|\dd t
 \leq \frac{r}{n}\|F\|_\infty \qquad (0<r\leq R).
\end{equation}
Hence \(v'(0)=v'(R)=0\) and \(U(x)=v(|x|)\) is \(C^1\) up to the
boundary. Integration by parts in \(r\) against
\(\zeta(r\omega)\), followed by integration over \(\omega\in\mathbb S^{n-1}\),
gives the weak equation for every \(\zeta\in C^1(\overline{B_R})\).

For \(F=\lambda a g(v)\), the endpoint conditions yield
\begin{equation}\label{eq:balance}
 \int_0^R b(r)g(v(r))\dd r=0.
\end{equation}
If \(g\in C^1(0,\infty)\) and \(g'>0\), the negative mean is
necessary for a positive solution when \(a\not\equiv0\). Indeed,
such a solution is nonconstant and
\[
 \lambda\int_0^R b(r)\dd r
 =-\int_0^R\frac{P'(r)}{g(v(r))}\dd r
 =-\int_0^R\frac{r^{n-1}g'(v(r))\,v'(r)^2}
 {g(v(r))^2\sqrt{1-v'(r)^2}}\dd r<0.
\]

For the small-parameter arguments, suppose also that \(g\) is
positive, increasing and convex on \((0,\infty)\), with
\(g\in C^1(0,\infty)\). For a positive solution write
\(M=\max_{[0,R]}v\) and \(\osc v=\max v-\min v\).
Put \(C_a=R^2\|a\|_\infty/(2n)\). By \eqref{eq:slope},
\(\osc v\leq C_a\lambda g(M)\). Convexity of \(g\) and
\eqref{eq:balance} give
\begin{equation}\label{eq:derivative}
 \begin{aligned}
 0<-\int_0^R b(r)\dd r
 &=\int_0^R b(r)\left(\frac{g(v(r))}{g(M)}-1\right)\dd r\\
 &\leq\|b^-\|_{L^1}\frac{g'(M)}{g(M)}\osc v
 \leq C_a\|b^-\|_{L^1}\lambda g'(M).
 \end{aligned}
\end{equation}
In particular, along any sequence of positive solutions with
\(\lambda\to0^+\), we have \(M\to\infty\), since convexity bounds
\(g'(M)\) from above whenever \(M\) is bounded.

\subsection{A radial flux estimate}

For the degree argument we use the perturbed equation
\begin{equation}\label{eq:perturbed}
 P'=-\lambda b(r)g(v)-\alpha r^{n-1}h(r),\qquad
 P(0)=P(R)=0,\qquad h=\mathbf 1_I,\quad \alpha\geq0.
\end{equation}
Set \(B=\|b^-\|_{L^\infty(0,R)}\) and \(q_c=R^{n-1}\phi(c)\)
for \(0<c<1\). We adapt the argument of \cite[Section~3.2]{BFZ}
to the radial flux. We compare the gain up to either endpoint of \(I_i\)
with the subsequent loss up to the first return of \(|P|\) to \(q_c\).
We shall estimate both terms using the value of the solution at
the same endpoint.

\begin{lemma}\label{lem:flux}
Assume \textup{(A)} and \textup{(G\(_0\))}. Let \(v\geq0\) solve
\eqref{eq:perturbed} and let \(M=\max_{[0,R]}v\). Some
\(\xi\in I\) satisfies \(v(\xi)=M\). For any such \(\xi\in I_i\),
choose either endpoint \(e\ne\xi\) of \(I_i\), and let \(J\) be the
closed segment joining \(\xi\) to \(e\). Then \(v\) is nonincreasing
as one moves from \(\xi\) to \(e\), and for every \(0<c<1\),
\begin{equation}\label{eq:flux}
 \lambda\int_J b(r)g(v(r))\dd r
 \leq |P(e)|\leq q_c+\frac{\lambda B}{c}G(v(e)).
\end{equation}
\end{lemma}

\begin{proof}
On each gap between the \(I_i\), \(h=0\) and \(b\leq0\) a.e., so
\eqref{eq:perturbed} gives that \(P\) is nondecreasing. Since \(P\)
has the sign of \(v'\), a maximum over the closed gap is attained
at an endpoint. On a gap abutting \(0\) or \(R\), the zero boundary flux
allows us to take that endpoint in \(I\).

Let \(\epsilon=\operatorname{sgn}(e-\xi)\), put \(r(t)=\xi+\epsilon t\)
and write \(d=|e-\xi|\). Continue in the same direction to the first
\(T>0\) with \(r(T)\in\{0,R\}\), so \(d\leq T\).
For \(z(t)=v(r(t))\) and \(Q(t)=-\epsilon P(r(t))\) we have
\(Q(0)=Q(T)=0\) and
\[
 Q'(t)=\lambda b(r(t))g(z(t))+\alpha r(t)^{n-1}h(r(t)),
 \qquad -z'(t)=\psi\!\left(\frac{Q(t)}{r(t)^{n-1}}\right)
 \quad (0<t<T)
\]
with the first equality holding a.e. Here \(v'(\xi)=0\) also when
\(\xi=0\) or \(R\). On \([0,d]\) the flux \(Q\) is nondecreasing,
so \(z\) is nonincreasing. Integrating \(Q'\) gives the lower bound in
\eqref{eq:flux} since \(Q(d)=|P(e)|\).

It remains to consider \(Q(d)>q_c\). In this case \(d<T\), and there
is a first \(t_*\in(d,T)\) with \(Q(t_*)=q_c\). For \(d\leq t\leq t_*\)
we have \(r(t)>0\) and
\[
 -z'(t)\geq\psi(q_c/R^{n-1})=c.
\]
This bound also holds when the radius decreases towards zero. Hence
\[
 \begin{aligned}
 Q(d)-q_c
 &=-\int_d^{t_*}Q'(t)\dd t
 \leq\lambda B\int_d^{t_*}g(z(t))\dd t\\
 &\leq\frac{\lambda B}{c}
       \int_d^{t_*}g(z(t))(-z'(t))\dd t
 =\frac{\lambda B}{c}\bigl(G(v(e))-G(z(t_*))\bigr).
 \end{aligned}
\]
Since \(G\geq0\), this proves \eqref{eq:flux}.
\end{proof}

\subsection{A degree criterion}

\begin{lemma}\label{lem:degree}
Assume \textup{(A)} and \textup{(G\(_0\))}, and fix \(\lambda>0\).
If the maxima of all nonnegative solutions of \eqref{eq:perturbed}
are bounded uniformly in \(\alpha\geq0\), then \eqref{eq:neumann}
has a positive radial solution.
\end{lemma}

\begin{proof}
We use the degree computations of Boscaggin and Feltrin
\cite[Lemmas~2.1 and 2.2]{BF}, with the perturbation in
\eqref{eq:perturbed}.

\emph{The fixed point map.}
On \(X=C([0,R])\) with the supremum norm, put
\[
 f(r,s)=
 \begin{cases}
  \lambda a(r)g(s),& s\geq0,\\
  -s,&s<0,
 \end{cases}
 \qquad
 \mathcal A_\alpha(v;r)=\int_0^r t^{n-1}
       \bigl(f(t,v(t))+\alpha h(t)\bigr)\dd t.
\]
For \(0\leq\theta\leq1\) and \(\alpha\geq0\) let
\[
 (T_{\theta,\alpha}v)(r)=
 v(0)+\frac{\mathcal A_\alpha(v;R)}{R^{n-1}}
 +\int_0^r\psi\!\left(-\frac{\theta\mathcal A_\alpha(v;t)}{t^{n-1}}\right)\dd t.
\]
The quotient is \(O(t)\) at zero on bounded sets of \(v,\alpha\).
Boundedness of \(a\) and uniform continuity of \(g\) on compact intervals
give joint continuity. The maps are compact by Arzel\`a--Ascoli, since
on bounded sets their values are uniformly bounded and \(1\)-Lipschitz.

A fixed point satisfies \(\mathcal A_\alpha(v;R)=0\) by evaluation at
zero. For \(\theta>0\), differentiation gives
\(-P'=\theta r^{n-1}(f(r,v)+\alpha h)\) with zero endpoint flux.
Conversely, integration recovers the fixed point equation. Testing with
\(v^-=\max\{-v,0\}\) yields
\[
 0\geq \int_0^R P(v^-)'\dd r
 =\theta\int_0^R r^{n-1}(v^-+\alpha h)v^-\dd r\geq0.
\]
Thus all such fixed points are nonnegative. At \(\theta=1\)
they are precisely the nonnegative solutions of \eqref{eq:perturbed}.

\emph{Degree near zero.}
Suppose \(v_j=T_{\theta_j,0}v_j\), \(0<\theta_j\leq1\), and
\(d_j=\|v_j\|_\infty\to0^+\). By \eqref{eq:slope},
\[
 0\leq 1-\frac{v_j(r)}{d_j}
 \leq \frac{\osc v_j}{d_j}
 \leq\frac{\lambda R^2\|a\|_\infty}{2n}
      \frac{\max_{0\leq s\leq d_j}g(s)}{d_j}\longrightarrow0,
\]
where the convergence follows from \(g(s)=o(s)\). The second limit in
\textup{(G\(_0\))} gives \(g(v_j)/g(d_j)\to1\) uniformly.
Dividing \eqref{eq:balance} for \(v_j\) by \(g(d_j)\) and passing to
the limit contradicts \(\int_0^R b<0\).

Write \(B_d^X=\{v\in X:\|v\|_\infty<d\}\). For small \(d>0\)
the homotopy therefore has no fixed point on \(\partial B_d^X\)
for \(0<\theta\leq1\). At \(\theta=0\) the range consists of
constants. On that subspace \(\mathrm{Id}-T_{0,0}\) is
\(s\mapsto-\mathcal A_0(s;R)/R^{n-1}\), negative at \(-d\) and
positive at \(d\). Finite-dimensional reduction and homotopy invariance
give
\[
 \degLS(\mathrm{Id}-T_{1,0},B_d^X,0)=1.
\]

\emph{Degree on a large ball.}
Choose \(D>d\) larger than the uniform bound in the hypothesis.
There are no fixed points of \(T_{1,\alpha}\) on \(\partial B_D^X\)
for any \(\alpha\geq0\). Integration of \eqref{eq:perturbed} also gives
\[
 \alpha\int_I r^{n-1}\dd r
 \leq \lambda\|b^-\|_{L^1(0,R)}\max_{0\leq s\leq D}g(s).
\]
Thus for large \(\alpha\) there are no fixed points in
\(\overline{B_D^X}\), and the homotopy in \(\alpha\) yields degree zero
on \(B_D^X\) at \(\alpha=0\).

By additivity the degree on \(B_D^X\setminus\overline{B_d^X}\)
is \(-1\). Hence there is a nonzero nonnegative solution \(v\).
To see that it is positive, choose \(C\) with \(g(s)\leq Cs\) on
\([0,D]\). At any zero \(r_0\) of \(v\) we have \(P(r_0)=0\).
Away from the origin the inequalities
\(|v'|\leq |P|/r^{n-1}\) and \(|P'|\leq \lambda C|b|v\)
then force \(v=P=0\) locally by Gronwall's inequality in both
available directions. If \(v(0)=0\), apply the first inequality in
\eqref{eq:slope} with
\(|F(t)|\leq\lambda C\|a\|_\infty\max_{[0,\rho]}v\) on \([0,\rho]\).
Integration from \(0\) to \(r\leq\rho\) and maximization give
\[
 \max_{[0,\rho]}v
 \leq\frac{\lambda C\|a\|_\infty\rho^2}{2n}\max_{[0,\rho]}v.
\]
For small \(\rho\) this forces \(v=0\) near zero as well.
Thus the zero set is both open and closed in \([0,R]\), and must
be empty.
\end{proof}

\section{Proof of the Main Theorem}\label{sec:proof}

\subsection{Existence for every positive parameter}

\begin{proof}[Proof of Theorem~\ref{thm:existence}]
Fix \(\lambda>0\). By Lemma~\ref{lem:degree}, it suffices to bound
the maxima of nonnegative solutions of \eqref{eq:perturbed}
independently of \(\alpha\).
Choose \(\beta>K\) and then \(c\in(0,1)\) close enough to \(1\) so that
\[
 K<\beta<\liminf_{s\to\infty}\frac{g(s)}{G(s)},
 \qquad \gamma=\frac{\beta A_*}{2}-\frac{B}{c}>0.
\]
Then \(g\geq\beta G\) on some \([s_0,\infty)\), \(s_0>0\), so
\(G(s)\geq G(s_0)e^{\beta(s-s_0)}\) there.
Let \(v\geq0\) solve \eqref{eq:perturbed} with \(M=\max v>s_0+R\).
By Lemma~\ref{lem:flux}, a maximum occurs at some \(\xi\in I_i\).
Choose the endpoint \(e\) for which the segment \(J\) carries at
least \(A_i/2\) of the mass. Since \(v(r)\geq v(e)\geq M-R\) on \(J\),
\[
 \lambda\frac{\beta A_*}{2}G(v(e))
 \leq\lambda\int_J b(r)g(v(r))\dd r
 \leq q_c+\frac{\lambda B}{c}G(v(e)).
\]
Consequently \(\lambda\gamma G(M-R)\leq q_c\). Since
\(G(s)\to\infty\) as \(s\to\infty\), this bounds \(M\) independently
of \(\alpha\) and completes the proof.
\end{proof}

\subsection{The small-parameter limit}

\begin{proof}[Proof of Theorem~\ref{thm:asymptotics}]
For \(g(s)=e^{s^p}-1\), \(p>1\), we have \(g(s)\sim s^p\) at zero
and, by l'H\^opital's rule,
\begin{equation}\label{eq:primitive}
 \lim_{s\to\infty}\frac{G(s)}{g(s)}
 =\lim_{s\to\infty}\frac{1-e^{-s^p}}{p s^{p-1}}=0.
\end{equation}
Since \(G(s),g(s)>0\) for \(s>0\), this gives
\(g(s)/G(s)\to+\infty\) as \(s\to\infty\).
Theorem~\ref{thm:existence} gives existence. For any positive radial
solution write
\[
 L=L_\lambda,\qquad M=\max_{[0,R]}v,\qquad m_v=\min_{[0,R]}v.
\]
We use \eqref{eq:derivative} to bound \(m_v\) from below, then
apply Lemma~\ref{lem:flux} to bound \(M\) from above.

\emph{Lower bound.}
Take \(\eta>0\), either fixed or of the form
\begin{equation}\label{eq:eta}
 \eta=C\frac{\log L}{L^{p-1}},\qquad \frac{pC}{2}>n(p-1).
\end{equation}
In both cases \(L-\eta>0\) for large \(L\), and
\[
 E:=\lambda e^{(L-\eta)^p}
 =\exp\!\left(-\int_{L-\eta}^L p s^{p-1}\dd s\right)
 \leq \exp\!\left(-\frac p2\,\eta L^{p-1}\right).
\]
Thus \(L^{p-1}E\to0\) and \(E^{1/n}=o(\eta)\).
If \(M\leq L-\eta\), then
\(\lambda g'(M)\leq pL^{p-1}E\), contradicting
\eqref{eq:derivative} for small \(\lambda\).

Suppose now that \(m_v\leq L-2\eta\). Starting at a minimum point
and moving towards a maximum point, stop at the first point where
\(v=L-\eta\). Along this segment \(J_0\) the flux starts at zero and
\[
 |P(r)|\leq\lambda\int_{J_0}|b(t)|g(v(t))\dd t
 \leq\|b\|_{L^1}E=:D_\lambda.
\]
For \(r>0\) in \(J_0\), we have
\(|v'(r)|\leq\min\{1,D_\lambda/r^{n-1}\}\).
On the part with \(r\leq D_\lambda^{1/n}\) we use \(|v'|\leq1\),
and elsewhere \(|v'|\leq D_\lambda^{1/n}\). Hence
\[
 \eta\leq L-\eta-m_v\leq\int_{J_0}|v'(r)|\dd r
 \leq (1+R)D_\lambda^{1/n}=o(\eta),
\]
a contradiction. We have proved \(m_v>L-2\eta\) for small \(\lambda\).

\emph{An upper bound for the endpoint flux.}
Let \(\xi\in I_i\) be a maximum point and \(J\) the segment from
\(\xi\) to an endpoint \(e\) as in Lemma~\ref{lem:flux}.
Suppose \(\int_J b\geq\mu>0\), with \(\mu\) independent of \(v\)
and \(\lambda\). Since \(g\) is increasing,
\[
 \lambda\mu g(v(e))\leq |P(e)|
 \leq q_{1/2}+2\lambda B G(v(e)).
\]
As \(v(e)\geq m_v\to\infty\) uniformly,
\eqref{eq:primitive} gives
\(2\lambda B G(v(e))\leq \lambda\mu g(v(e))/2\leq |P(e)|/2\)
for small \(\lambda\). Thus
\begin{equation}\label{eq:bounded}
 \lambda\int_J b(r)g(v(r))\dd r\leq |P(e)|\leq2q_{1/2}.
\end{equation}

\emph{Upper bound for the maximum.}
Fix \(\eta>0\). To include weights with zero intervals, let \(S_i\)
be the support in \(I_i\) of the measure \(b(r)\dd r\) restricted
to \(I_i\). We may choose \(\xi\in S_i\). Indeed, at a maximum
point \(v'=0\), by the interior maximum condition or the Neumann
condition at an endpoint of \([0,R]\). Thus \(P=0\) there. If
the point lies outside \(S_i\), then \(P'=0\) a.e.\ on the component
of \(I_i\setminus S_i\) containing it, so \(v\) is constant up to
an endpoint in \(S_i\). Such an endpoint exists because \(A_i>0\).

For each \(i\), the map
\(x\mapsto\int_{I_i\cap[x-\eta,x+\eta]} b(r)\dd r\)
is continuous and strictly positive on the compact set \(S_i\).
Consequently
\[
 \mu_\eta=\frac12\min_{1\leq i\leq m}\min_{x\in S_i}
          \int_{I_i\cap[x-\eta,x+\eta]} b(r)\dd r>0.
\]
Choose the side of \(\xi\) on which the mass within distance \(\eta\)
is at least \(\mu_\eta\), and take \(J\) up to the corresponding
endpoint of \(I_i\). On this initial part of \(J\) we have
\(v\geq M-\eta\). If \(M\geq L+2\eta\), then \eqref{eq:bounded} gives
\begin{equation}\label{eq:contradiction}
 2q_{1/2}\geq \mu_\eta\lambda g(L+\eta)
 \geq \mu_\eta\bigl(e^{p\eta L^{p-1}}-\lambda\bigr),
\end{equation}
where we used convexity of \(s^p\). The right-hand side tends to
infinity. Thus \(M<L+2\eta\) for every fixed \(\eta>0\) and all
sufficiently small \(\lambda\). Together with the lower bound this
proves \eqref{eq:profile}.

\emph{Quantitative estimate.}
Assume \(a\geq a_0>0\) a.e.\ on \(I\) and take \(\eta\) as in
\eqref{eq:eta}. This time choose the longer of the two segments from
\(\xi\) to the endpoints of \(I_i\). Its length is at least
\(\ell=\frac12\min_i(\tau_i-\sigma_i)>0\).
Every subinterval of \(I_i\) of length \(t\) carries mass at least
\(a_0\int_0^t r^{n-1}\dd r=a_0t^n/n\). Thus \eqref{eq:bounded}
applies with the fixed number \(\mu=a_0\ell^n/n\).
For large \(L\), the initial segment of length \(\eta<\ell\) carries
mass at least \(a_0\eta^n/n\). If \(M\geq L+2\eta\), the argument of
\eqref{eq:contradiction} now gives
\[
 2q_{1/2}\geq\frac{a_0}{n}\eta^n\bigl(L^{pC}-\lambda\bigr)
 \longrightarrow\infty,
\]
since \(pC>n(p-1)\). We conclude that
\(L-2\eta<m_v\leq M<L+2\eta\), proving \eqref{eq:rate}.
\end{proof}

\subsection{The threshold for one sign change}\label{sec:threshold}

\begin{proof}[Proof of Theorem~\ref{thm:threshold}]
The function \(t\mapsto e^{\rho t}\Phi(t)\) is negative at zero and
tends to infinity as \(t\to\infty\), as is seen by restricting the
positive part to \([0,\rho/2]\). Differentiating gives
\[
 \frac{\dd}{\dd t}\bigl(e^{\rho t}\Phi(t)\bigr)
 = e^{\rho t}\bigl(\rho\Phi(t)+\Phi'(t)\bigr)
 = \int_0^R(\rho-r)b(r)e^{t(\rho-r)}\dd r > 0.
\]
In particular \(\Phi'(\mu_*)>0\).

Suppose first that positive radial solutions exist along a sequence
\(\lambda\to0^+\). For \(g(s)=s^q e^{\mu s}\), \(q>1\), \(\mu\geq0\),
the estimate \eqref{eq:derivative} gives \(M=\max v\to\infty\).
Hence \(s=v(\rho)\geq M-R\to\infty\). By the slope bound,
\(v(r)\leq s+\rho-r\) for \(r\leq\rho\) and
\(v(r)\geq s+\rho-r\) for \(r\geq\rho\). For \(s>R\) we obtain
\[
 0=\int_0^R b(r)\frac{g(v(r))}{g(s)}\dd r
 \leq\int_0^R b(r)\frac{g(s+\rho-r)}{g(s)}\dd r
 \longrightarrow e^{\mu\rho}\Phi(\mu),
\]
because the quotient on the right converges uniformly.
This excludes \(\mu<\mu_*\).

Now let \(\mu\geq\mu_*\) and fix \(\lambda>0\). Since
\textup{(G\(_0\))} holds, Lemma~\ref{lem:degree} reduces existence
to an upper bound on the maxima of nonnegative solutions of
\eqref{eq:perturbed}, uniform in \(\alpha\geq0\).

Suppose to the contrary that \(M\to\infty\) along such solutions. For \(M>R\) set
\(k=\lambda a_0 g(M-R)/n\). Integrating from zero for \(r\leq\rho\)
and from \(R\) for \(r\geq\rho\) gives
\[
 -P(r)\geq
 \begin{cases}
 k r^n,&0\leq r\leq\rho,\\
 k(R^n-r^n),&\rho\leq r\leq R.
 \end{cases}
\]
The first bound uses \(\alpha h\geq0\), while the second uses
\(h=0\) a.e.\ on \((\rho,R)\). In particular \(P<0\) in \((0,R)\)
and \(M=v(0)\). Since \(R^n-r^n\geq r^{n-1}(R-r)\),
\[
 -v'(r)=\psi\!\left(\frac{-P(r)}{r^{n-1}}\right)
 \geq\psi(k\min\{r,R-r\})\qquad (0<r<R).
\]
Integrating \(1+v'\) from \(0\) to \(r\) yields
\[
 0\leq v(r)-(M-r)
 \leq 2\int_0^{R/2}\bigl(1-\psi(kt)\bigr)\dd t
 \leq\frac{2}{k},
\]
since \(\int_0^\infty(1-\psi(y))\dd y=1\).
For fixed \(\lambda>0\) and \(\mu\geq\mu_*>0\),
\(1/k=o(M^{-2})\) independently of \(\alpha\).
Thus \(v(r)=M-r+o(M^{-2})\) uniformly on \([0,R]\), and
\[
 \frac{g(v(r))}{g(M)}
 =\left(\frac{v(r)}{M}\right)^q e^{\mu(v(r)-M)}
 =e^{-\mu r}\left(1-\frac{qr}{M}+O(M^{-2})\right).
\]
The perturbation in \eqref{eq:perturbed} has nonnegative integral.
Dividing the integrated equation by \(\lambda g(M)\) therefore gives
\[
 0\geq\int_0^R b(r)\frac{g(v(r))}{g(M)}\dd r
 =\Phi(\mu)+\frac{q}{M}\Phi'(\mu)+O(M^{-2}).
\]
For \(\mu>\mu_*\) the constant term is positive. At equality the
constant term vanishes and the coefficient of \(1/M\) is positive.
In either case the right-hand side is positive for large \(M\),
a contradiction. Lemma~\ref{lem:degree} now gives existence.
\end{proof}

For the weight in Example~\ref{ex:step} with \(n=2\), direct integration gives
\[
 t^2e^{2t}\Phi(t)
 =e^{2t}-2(1+t)e^t+1+2t=(e^t-1)(e^t-1-2t).
\]
Thus the exact threshold is the positive root of \(e^t=1+2t\),
which lies between \(1\) and \(2\), whereas \eqref{eq:growth} requires \(\mu>8\).

\section*{Statements and Declarations}
\noindent\textbf{Funding.} This work was supported by the National Natural
Science Foundation of China (No.~12361040).

\noindent\textbf{Data availability.} No datasets were generated or analyzed in this study.

\clearpage
\renewcommand{\refname}
\end{document}